\documentclass[a4paper,11pt]{article}

\usepackage[margin=1in]{geometry}
\usepackage[T1]{fontenc}
\usepackage[utf8]{inputenc}
\usepackage{lmodern}
\usepackage{amsmath,amssymb,amsthm}
\usepackage{microtype}
\usepackage{setspace}
\usepackage{needspace}
\usepackage[skip=6pt,indent=0pt]{parskip}
\usepackage{graphicx}
\usepackage{booktabs}
\usepackage[authoryear,round]{natbib}
\usepackage[dvipsnames]{xcolor}
\usepackage[unicode,colorlinks=true,allcolors=blue]{hyperref}
\usepackage{bookmark}

\newtheorem{theorem}{Theorem}

\newtheorem{proposition}{Proposition}
\AddToHook{env/theorem/before}{\Needspace{8\baselineskip}}

\hypersetup{
  pdftitle={On the failure of bootstrapping the zeroth Betti curve},
  pdfauthor={Wen Su},
  pdfkeywords={Bootstrap inconsistency; Geometric rescaling; Zeroth Betti curve}
}

\title{\bfseries On the failure of bootstrapping the zeroth Betti curve}
\author{Wen Su\thanks{Email address: \href{mailto:wen.su@maths.ox.ac.uk}{\nolinkurl{wen.su@maths.ox.ac.uk}}.}\\
  \small\textit{Mathematical Institute, University of Oxford}}
\date{1 December 2026}

\begin{document}
\pagestyle{plain}

\maketitle

\noindent\textbf{Abstract.}
We study why the ordinary bootstrap fails for the zeroth Betti curve even after rescaling the connection distance. \citet{RKP2023} illustrate such a rescaling to account for the smaller number of distinct observations in a bootstrap sample and ask whether a corrected ordinary bootstrap can be consistent. We examine corrections based on the expected and realised numbers of distinct observations and show that both remain inconsistent even after matching the marginal variances. Under the expected-count correction, fluctuations in the distinct count inflate the bootstrap variance at small scales. Under the realised-count correction, overlap between resamples leads to a strict variance deficit at every fixed positive scale whenever the expected fraction of original observations appearing in a resample is bounded away from zero. This motivates resampling fewer observations. We show that both corrections recover the joint sampling law at finitely many scales when the resample size $m$ satisfies $m\to\infty$ and $m/n\to0$. Simulations illustrate the failure mechanisms.

\noindent\textit{Keywords:} Bootstrap inconsistency; Geometric rescaling; Zeroth Betti curve.

\section{Introduction}

The zeroth Betti curve counts the connected components of a point cloud as the connection distance varies.
It gives the number of clusters at each cut of a single-linkage hierarchy \citep{Hartigan1981,CarlssonMemoli2010}.
The joint sampling distribution of these counts is useful for constructing simultaneous confidence bands for the mean curve \citep{RKP2023}.

We ask whether the ordinary bootstrap \citep{Efron1979} can estimate this distribution from a single point cloud.
For $n$ independent observations from a bounded Lipschitz density on $[0,1]^d$, we use connection distances $tn^{-1/d}$ at finitely many fixed scales $t>0$, with $d$ fixed.
At these distances the expected number of neighbours of a sampled point stays of constant order as $n$ grows.

It is well known that the ordinary bootstrap can be inconsistent \citep{BickelFreedman1981}, even for asymptotically normal statistics such as fixed-neighbour matching estimators and Chatterjee's rank correlation under independence \citep{AbadieImbens2008,LinHan2024}.
In one dimension the component count is determined by successive spacings, and ordinary resampling is known to fail for the empirical spacings process because repeated observations create zero spacings \citep{JQ1995}.
For the Betti curve, repetitions leave component counts unchanged, so a resample of size $n$ acts as a cloud with only about $0.632n$ distinct points on average.
\citet{RKP2023} establish consistency of a smoothed bootstrap for persistent Betti numbers and illustrate a distance rescaling for the smaller cloud, leaving open whether a corrected ordinary bootstrap can be consistent.

We study two corrections that set the connection distance using the expected or realised number of distinct points.
Under the expected-count correction, fluctuations in this number inflate the average conditional variance at small scales.
Under the realised-count correction, conditional centring subtracts the covariance contribution of points shared by two independently drawn resamples from the same data.
This gives a strict variance deficit at every fixed positive scale whenever the expected distinct count is bounded below by a positive fraction of $n$.
Both corrections give the wrong correlation between scales $t$ and $2t$ for sufficiently small fixed $t$, even after matching the average conditional variances to the sampling variances.

These mechanisms motivate an $m$-out-of-$n$ bootstrap \citep{BGZ1997}.
When $m/n\to0$, the fraction of distinct points shared by two resamples vanishes and fluctuations in the distinct count are negligible on the $\sqrt m$ scale.
We show that both corrections consistently estimate the joint sampling distribution if, in addition, $m\to\infty$.
Simulations illustrate the two failure mechanisms and compare the smaller-resample corrections with a smoothed bootstrap.
\section{Rescaling the ordinary bootstrap}
\label{sec:setup}

Let $X_{1:n}=(X_1,\ldots,X_n)$ be independent observations from an unknown bounded Lipschitz density $f$ on $[0,1]^d$, with $d$ fixed.
For a point cloud $\mathcal X$, let $\beta_0(\mathcal X;r)$ count the connected components of the graph in which two points are joined if their Euclidean distance is at most $r$.
For fixed $t>0$, we use the connection distance $tn^{-1/d}$ to keep the expected number of neighbours of a sampled point of constant order as $n$ grows.
Define the component count and its centred and scaled version by
\begin{equation}
\label{eq:original}
H_n(t)=\beta_0(X_{1:n};tn^{-1/d}),
\qquad
G_n(t)=\frac{H_n(t)-\mathbb E_f H_n(t)}{\sqrt n}.
\end{equation}
We seek to approximate the joint sampling law of $G_n(t)$ at finitely many fixed scales.
For $\boldsymbol t=(t_1,\ldots,t_k)\in(0,\infty)^k$, write
$G_n(\boldsymbol t)=(G_n(t_1),\ldots,G_n(t_k))$ and let
$G_n^\circ(\boldsymbol t)$ denote the corresponding bootstrap vector.
We use the bounded Lipschitz criterion for bootstrap consistency
\citep{BucherKojadinovic2019}.
The bootstrap is consistent for the finite-dimensional distributions at $f$
if, for every fixed $k\geq 1$ and every fixed $\boldsymbol t\in(0,\infty)^k$,
\begin{equation}
\label{eq:bootstrap-consistency}
d_{\mathrm{BL}}\bigl(
  \mathcal L\{G_n^\circ(\boldsymbol t)\mid X_{1:n}\},
  \mathcal L_f\{G_n(\boldsymbol t)\}
\bigr)
\xrightarrow{\mathbb P_f}0.
\end{equation}
Here $d_{\mathrm{BL}}$ denotes the bounded Lipschitz distance between probability laws on $\mathbb R^k$.

An ordinary bootstrap sample $X_n^*$ consists of $n$ independent draws with replacement from $X_{1:n}$.
Repeating a point leaves the component count unchanged, so the count depends only on the $K$ distinct points in the resample.
We compare two rescalings of the connection distance, based on the expected and realised numbers of distinct points.
Throughout, $\mathbb E^*$ and $\operatorname{cov}^*$ condition on $X_{1:n}$ and average over the resampling randomness, including $K$.

\subsection{Rescaling by the expected number of distinct points}
\label{sec:fixed-failure}

The expected number of distinct points is $\mathbb E K=n\{1-(1-1/n)^n\}=qn+O(1)$, where $q=1-e^{-1}$.
The expected-count correction uses the leading term $qn$ to set the connection distance and normalise the centred bootstrap count.
This gives
\begin{equation}
\label{eq:bootstrap}
H_n^*(t)=\beta_0\{X_n^*;t(qn)^{-1/d}\},
\quad
G_n^*(t)=\frac{H_n^*(t)-\mathbb E^*\{H_n^*(t)\}}{\sqrt{qn}}.
\end{equation}

At zero connection distance, the original sample has $n$ components almost surely, whereas the bootstrap sample has $K$.
The fluctuations in $K$ are of order $\sqrt n$, with
\begin{equation}
\label{eq:occupancy}
\frac{\operatorname{var}(K)}{qn}
\longrightarrow \alpha=\frac{e-2}{e(e-1)}\approx 0.1538.
\end{equation}
We compare the sampling covariance with the conditional bootstrap covariance averaged over the original sample,
\begin{equation}
\label{eq:covariance-functions}
S_n(t,s)=\operatorname{cov}_f\{G_n(t),G_n(s)\},
\quad
B_n(t,s)=\mathbb E_f\!\left[\operatorname{cov}^*\{G_n^*(t),G_n^*(s)\}\right].
\end{equation}
Let $v_d$ be the volume of the Euclidean unit ball and $m_2=\int_{[0,1]^d}f(x)^2\,dx$.

\begin{theorem}
\label{thm:general}
Fix $d\ge1$ and $M\ge1$, and let $f\le M$ be a Lipschitz density on $[0,1]^d$.
There exists $\varepsilon_0(d,M)>0$ such that, for every fixed $0<\varepsilon<\varepsilon_0(d,M)$ and $t,s\in\{\varepsilon,2\varepsilon\}$,
\begin{equation}
\label{eq:small-covariances}
\begin{aligned}
&S_n(t,s)=\tfrac12v_dm_2\min(t,s)^d+O_{d,M}(\varepsilon^{3d/2})+o(1),\\
&B_n(t,s)=\alpha+O_{d,M}(\varepsilon^{d/2})+o(1).
\end{aligned}
\end{equation}
The $O$ bounds are uniform over these densities, and the $o(1)$ terms tend to zero as $n\to\infty$ for each fixed $f$ and $\varepsilon$.
In particular,
\begin{equation}
\label{eq:variance-gap}
\liminf_{n\to\infty}\{B_n(\varepsilon,\varepsilon)-S_n(\varepsilon,\varepsilon)\}>0.
\end{equation}
\end{theorem}

At sufficiently small positive scales, the average bootstrap variance retains the contribution $\alpha$ from fluctuations in $K$, while the sampling variance is of order $\varepsilon^d$.
Together with uniform fourth-moment bounds, this variance gap rules out the consistency criterion \eqref{eq:bootstrap-consistency} at the single scale $\varepsilon$.
The proof is given in Appendix~\ref{sec:general-proof}.

\subsection{Rescaling by the realised number of distinct points}
\label{sec:interval}

Under the expected-count correction, fluctuations in $K$ contribute to the bootstrap variance at small connection distances.
At zero distance, dividing the component count by $K$ makes it identically one.
This motivates centring the component count per distinct point and using the realised count $K$ to set the connection distance.
Using the same $n$ bootstrap draws, define
\begin{equation}
\label{eq:per-k-bootstrap}
H_n^\dagger(t)=\beta_0\{X_n^*;tK^{-1/d}\},
\quad
G_n^\dagger(t)=\sqrt K\left[
\frac{H_n^\dagger(t)}{K}-\mathbb E^*\left\{\frac{H_n^\dagger(t)}{K}\right\}
\right].
\end{equation}
The conditional expectation averages over $K$.
Write $B_n^\dagger(t,s)=\mathbb E_f[\operatorname{cov}^*\{G_n^\dagger(t),G_n^\dagger(s)\}]$ for the average conditional covariance.

\begin{theorem}
\label{thm:per-k}
Let $f$ be a bounded Lipschitz density on $[0,1]^d$, with $d$ fixed.
For every fixed $t,s>0$, there is a bounded measurable function $h_{f,d}(\cdot;t,s)$ on $[0,1]$ such that\footnote{Appendix~\ref{sec:per-k-general-proof} defines $h_{f,d}$ through the covariance of changes in component count when the same point is added to two Poisson configurations that share a fraction $u$ of their intensity. The covariance also averages over the location of the added point.}
\begin{equation}
\label{eq:per-k-general-limits}
\begin{aligned}
&S_n(t,s)\longrightarrow\Sigma_{f,d}(t,s)=\int_0^1 h_{f,d}(u;t,s)\,du,\\
&B_n^\dagger(t,s)\longrightarrow B_{f,d}^\dagger(t,s)=\int_q^1 h_{f,d}(u;t,s)\,du.
\end{aligned}
\end{equation}
On any finite grid of distinct positive scales, the matrices formed from these kernels satisfy
\begin{equation}
0\prec(1-q)\boldsymbol\Sigma_{f,d}
\preceq\boldsymbol B_{f,d}^\dagger
\prec\boldsymbol\Sigma_{f,d},
\end{equation}
where $\preceq$ and $\prec$ denote the positive semidefinite and positive definite orders.
\end{theorem}

Two resamples drawn independently given the original sample each contain about $qn$ distinct points and share about $q^2n$ of them.
Thus about a fraction $q$ of the distinct points in one resample also appear in the other.
In the limit, conditional centring subtracts the covariance contribution of this overlap, $\int_0^q h_{f,d}(u;t,s)\,du$, from the sampling covariance.

The matrix inequality gives a strict variance deficit for every nonzero linear combination on a finite grid of distinct positive scales.
The moment argument in Appendix~\ref{sec:per-k-general-proof} shows that this deficit rules out \eqref{eq:bootstrap-consistency} at each fixed positive scale.
The counts per point, $H_n(t)/n$ and $H_n^\dagger(t)/K$, nevertheless converge in squared mean to the same deterministic limit.

In one dimension, the two corrections can be compared explicitly.
Under uniform sampling, the limiting sampling covariance is the classical spacings kernel \citep{Pyke1965},
\begin{equation}
\label{eq:sigma}
\Sigma(t,s)=e^{-\max(t,s)}-(1+ts)e^{-t-s}.
\end{equation}
For a bounded Lipschitz density $f$ on $[0,1]$, the limiting covariance of the expected-count correction differs from that of the realised-count correction by a rank-one term,
\begin{equation}
\label{eq:per-k-limits}
B_n(t,s)\longrightarrow B_f(t,s)
=B_{f,1}^\dagger(t,s)+\alpha A_f(t)A_f(s),
\end{equation}
where $A_f$ and the explicit covariance formulas are given in Appendix~\ref{sec:interval-proof}.
We next ask whether matching the variance at each scale can recover the correlations across scales.
\section{Matching marginal variances}
\label{sec:calibration}

Motivated by variance matching in bootstrap inference \citep{ElKarouiPurdom2018}, we rescale the bootstrap statistic at each scale so that its average conditional variance matches the corresponding sampling variance.
At the pair $(t_1,t_2)=(\varepsilon,2\varepsilon)$, let $G_n^\circ$ denote either $G_n^*$ or $G_n^\dagger$.
When the variances are positive, the oracle multipliers are
\begin{equation}
\label{eq:oracle-variance-calibration}
a_{n,j}^{\mathrm{or}}
=\left[\frac{S_n(t_j,t_j)}
{\mathbb E_f\{\operatorname{var}^*(G_n^\circ(t_j))\}}\right]^{1/2},
\qquad j=1,2.
\end{equation}

The sampling and bootstrap correlations at $(t_1,t_2)$ are
\begin{equation}
\begin{aligned}
&\rho_n
=\frac{S_n(t_1,t_2)}
{\{S_n(t_1,t_1)S_n(t_2,t_2)\}^{1/2}},\\
&\rho_n^*
=\frac{B_n(t_1,t_2)}
{\{B_n(t_1,t_1)B_n(t_2,t_2)\}^{1/2}},\quad
\rho_n^\dagger
=\frac{B_n^\dagger(t_1,t_2)}
{\{B_n^\dagger(t_1,t_1)B_n^\dagger(t_2,t_2)\}^{1/2}}.
\end{aligned}
\end{equation}
The positive oracle multipliers preserve the bootstrap correlations.
We also consider uniformly bounded deterministic multipliers and data-measurable multipliers that converge in probability to finite deterministic limits.

\begin{theorem}
\label{thm:diagonal}
Fix $d\ge1$ and $M\ge1$, and let $f\le M$ be a Lipschitz density on $[0,1]^d$.
There exists $\varepsilon_0(d,M)>0$ such that, for every fixed $0<\varepsilon<\varepsilon_0(d,M)$, neither correction satisfies \eqref{eq:bootstrap-consistency} at $(\varepsilon,2\varepsilon)$ after coordinatewise rescaling by the multipliers specified above, including the oracle multipliers in \eqref{eq:oracle-variance-calibration}.
The differences in squared correlations satisfy
\begin{equation}
\label{eq:correlation-gap}
\begin{aligned}
&(\rho_n^*)^2-\rho_n^2
=1-2^{-d}+O_{d,M}(\varepsilon^{d/2})+o(1),\\
&\rho_n^2-(\rho_n^\dagger)^2
=c_{f,d}\varepsilon^d+O_{d,M}(\varepsilon^{2d})+o(1),
\end{aligned}
\end{equation}
where $c_{f,d}$ is bounded away from zero over the stated density class.
The $o(1)$ terms are as $n\to\infty$ for fixed $f$ and $\varepsilon$.
\end{theorem}

For the expected-count correction, fluctuations in the same $K$ dominate both coordinates at small scales, pushing the bootstrap correlation towards one.
For the realised-count correction, the leading term of the bootstrap covariance is $1-q^2$ times that of the sampling covariance.
This common factor cancels in the correlation.
The difference arises at the next order, where connections among neighbouring points and variation in the local density give a discrepancy of order $\varepsilon^d$ in the squared correlation.
The proof is given in Appendix~\ref{sec:calibration-proof}.
\section[The m-out-of-n bootstrap]{The $m$-out-of-$n$ bootstrap}
\label{sec:m-out-of-n}

The covariance loss in \eqref{eq:per-k-general-limits} suggests reducing the overlap between resamples.
We draw a resample $X_{n,m}^*$ of $m$ observations with replacement from $X_{1:n}$ \citep{BGZ1997}.
Let $K$ be the number of distinct points in $X_{n,m}^*$, with
\begin{equation}
\label{eq:m-out-occupancy}
\kappa=\mathbb E K=n\{1-(1-1/n)^m\}.
\end{equation}
The expected fraction of distinct points in one resample that also occur in an independent resample is $\kappa/n$, which tends to zero when $m/n\to0$.

Set $H_{n,m}^*(t)=\beta_0\{X_{n,m}^*;t\kappa^{-1/d}\}$ and
$H_{n,m}^\dagger(t)=\beta_0\{X_{n,m}^*;tK^{-1/d}\}$.
The expected-count and realised-count corrections are
\begin{equation}
\label{eq:m-out-bootstrap}
\begin{aligned}
G_{n,m}^*(t)=\frac{H_{n,m}^*(t)-\mathbb E^*\{H_{n,m}^*(t)\}}{\sqrt\kappa},
\quad
G_{n,m}^\dagger(t)=\sqrt K\left[
\frac{H_{n,m}^\dagger(t)}{K}-\mathbb E^*\left\{\frac{H_{n,m}^\dagger(t)}{K}\right\}
\right].
\end{aligned}
\end{equation}

\begin{theorem}
\label{thm:m-out-of-n}
Let $f$ be a bounded Lipschitz density on $[0,1]^d$, with $d$ fixed.
Suppose $m=m_n\to\infty$ and $m/n\to0$.
For every fixed $k\ge1$ and $\boldsymbol t\in(0,\infty)^k$, each correction $G_{n,m}^\circ$ in \eqref{eq:m-out-bootstrap} satisfies
\begin{equation}
d_{\mathrm{BL}}\bigl(
\mathcal L\{G_{n,m}^\circ(\boldsymbol t)\mid X_{1:n}\},
\mathcal L_f\{G_n(\boldsymbol t)\}
\bigr)\xrightarrow{\mathbb P_f}0.
\end{equation}
\end{theorem}

Appendix~\ref{sec:m-out-of-n-proof} uses $\operatorname{var}(K)=O(m^2/n)$ to compare both corrections with the sampling law at size $\lfloor\kappa\rfloor\sim m$.
The joint central limit theorem of \citet[Theorem~3.3]{KP2025} gives the same limit at sizes $\lfloor\kappa\rfloor$ and $n$.
For each fixed bounded Lipschitz test function, the proof also gives an $O_P\{(m/n)^{1/2}+m^{-1/2}\}$ difference between its conditional bootstrap expectation and its expectation under the sampling law at size $\lfloor\kappa\rfloor$.

\section{Simulation study}
\label{sec:simulation}

We compare bootstrap variances, correlations across scales, joint distribution errors and simultaneous coverage for the zeroth Betti curve.

\subsection{Variance ratios}
\label{sec:simulation-variance}

We draw samples of size $n=400$ from the uniform and cosine densities on $[0,1]^d$, where the latter is $f(x)=1+0.7\cos(2\pi x_1)$, for $d=1,2,3$.
At scales $t=0.15,0.175,\ldots,1.10$, we compare the two corrections in Section~\ref{sec:setup} with the ordinary bootstrap, which uses distance $tn^{-1/d}$ and divides the conditionally centred count by $\sqrt n$.
For each design, the three methods use the same resampling indices for $600$ resamples from each of $800$ original samples.
We compute the sampling variance $S_n(t,t)$ exactly from uniform spacings for the one-dimensional uniform design and estimate it from $16{,}000$ independent samples of size $n$ for each other design.

\begin{figure}[!ht]
\centering
\includegraphics[width=\textwidth]{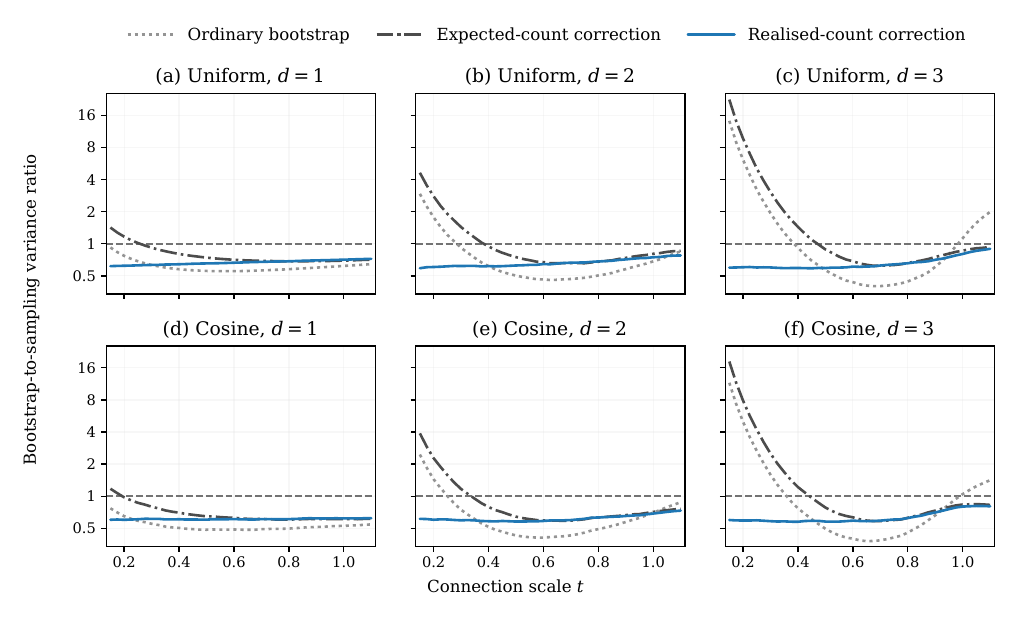}
\caption{Ratios of average conditional bootstrap variance to sampling variance ($n=400$), shown on a logarithmic scale.}
\label{fig:variance-ratios}
\end{figure}

In Figure~\ref{fig:variance-ratios}, the expected-count correction overestimates the variance at small scales and underestimates it at larger scales in all six designs.
Under uniform sampling at $t=0.15$, its average conditional variance is close to $0.15$ across dimensions, while the sampling variance falls from $0.103$ in $d=1$ to $0.00684$ in $d=3$, raising the ratio from $1.42$ to $22.5$.
This pattern agrees with Theorem~\ref{thm:general}.
The ratio crosses one near $t=0.26$, $0.38$ and $0.47$ in dimensions one, two and three under uniform sampling, and at smaller scales under the cosine density.
The ordinary bootstrap overestimates the variance at both ends of the grid in $d=3$.
The realised-count ratios range from about $0.58$ to $0.90$, consistent with the limiting variance deficit in Theorem~\ref{thm:per-k}.

\subsection{Correlations across scales}
\label{sec:simulation-correlation}

For uniform samples of size $n=400$ in $d=1,2,3$, we use $3{,}200$ original samples per dimension and $800$ resamples per sample, with common indices for the two corrections.
For the realised-count correction, we estimate the conditional centre of $H_n^\dagger(t)/K$ on one half of the resamples and the covariance of the resulting statistics on the other, then swap the halves and average.
We subtract an estimate of the contribution from estimating the centre, $\operatorname{var}^*(\sqrt K)\operatorname{cov}^*\{H_n^\dagger(t)/K,H_n^\dagger(s)/K\}/400$.

We compute the sampling covariance from exact finite-sample uniform spacings in $d=1$ and estimate it from $64{,}000$ independent samples of size $n$ in each of $d=2,3$.
We compute bootstrap correlations from the average conditional covariance matrices.
The positive oracle multipliers in \eqref{eq:oracle-variance-calibration} preserve these correlations.
Monte Carlo standard errors use separate delete-one jackknives over the original samples and, where applicable, the independent reference samples.

\begin{table}[!ht]
\centering
\caption{Cross-scale correlation gaps for uniform samples ($n=400$).
Entries are the signed differences $\rho_n^*-\rho_n$ and $\rho_n^\dagger-\rho_n$, with Monte Carlo standard errors in parentheses.}
\label{tab:correlation-gaps}
\small
\begin{tabular*}{\linewidth}{@{\extracolsep{\fill}}lcccccc@{}}
\toprule
& \multicolumn{3}{c}{Expected-count correction}
& \multicolumn{3}{c}{Realised-count correction} \\
\cmidrule(lr){2-4}\cmidrule(lr){5-7}
$(t_1,t_2)$ & $d=1$ & $d=2$ & $d=3$ & $d=1$ & $d=2$ & $d=3$ \\
\midrule
$(0.10,0.20)$ & $+0.1813$ & $+0.4343$ & $+0.6195$ & $-0.0122$ & $+0.0004$ & $-0.0056$ \\
 & {\footnotesize $(0.0004)$} & {\footnotesize $(0.0031)$} & {\footnotesize $(0.0036)$} & {\footnotesize $(0.0007)$} & {\footnotesize $(0.0034)$} & {\footnotesize $(0.0044)$} \\
\addlinespace[0.6ex]
$(0.25,0.50)$ & $+0.0736$ & $+0.1592$ & $+0.3225$ & $-0.0157$ & $-0.0048$ & $-0.0091$ \\
 & {\footnotesize $(0.0007)$} & {\footnotesize $(0.0035)$} & {\footnotesize $(0.0036)$} & {\footnotesize $(0.0007)$} & {\footnotesize $(0.0035)$} & {\footnotesize $(0.0037)$} \\
\addlinespace[0.6ex]
$(0.40,0.80)$ & $+0.0014$ & $-0.0892$ & $-0.1385$ & $-0.0168$ & $-0.0061$ & $-0.0056$ \\
 & {\footnotesize $(0.0009)$} & {\footnotesize $(0.0040)$} & {\footnotesize $(0.0040)$} & {\footnotesize $(0.0008)$} & {\footnotesize $(0.0039)$} & {\footnotesize $(0.0040)$} \\
\addlinespace[0.6ex]
$(0.55,1.10)$ & $-0.0343$ & $-0.0674$ & $-0.0907$ & $-0.0098$ & $+0.0228$ & $+0.0002$ \\
 & {\footnotesize $(0.0010)$} & {\footnotesize $(0.0039)$} & {\footnotesize $(0.0040)$} & {\footnotesize $(0.0009)$} & {\footnotesize $(0.0039)$} & {\footnotesize $(0.0040)$} \\
\bottomrule
\end{tabular*}
\end{table}

In Table~\ref{tab:correlation-gaps}, the expected-count gap at $(0.10,0.20)$ rises from $0.1813$ in $d=1$ to $0.6195$ in $d=3$, while it is negative at $(0.55,1.10)$ in all three dimensions.
The realised-count gaps are generally smaller. For example, at $(0.40,0.80)$ in $d=1$ the gap is $-0.0168$ with a Monte Carlo standard error of $0.0008$.
The expansions in \eqref{eq:correlation-gap} describe the differences in squared correlations at sufficiently small scales.

\subsection[m-out-of-n and smoothed bootstraps]{$m$-out-of-$n$ and smoothed bootstraps}
\label{sec:simulation-m-out-of-n}

Table~\ref{tab:joint-bootstrap-comparison} compares the two $m$-out-of-$n$ corrections with a smoothed bootstrap \citep{RKP2023} for the two densities in Section~\ref{sec:simulation-variance}.
For smoothing, we draw $n$ points from a Gaussian kernel density estimate with coordinatewise two-stage plug-in bandwidths, use distance $tn^{-1/d}$ and divide the conditionally centred count by $\sqrt n$.

At the pairs $(0.25,0.50)$ and $(0.40,0.80)$, we divide the centred sampling and bootstrap statistics by the marginal sampling standard deviations $S_n(t_j,t_j)^{1/2}$ and compare their joint CDFs on $\{-1.5,-1,\ldots,1.5\}^2$.
We subtract the estimated Monte Carlo variances of the empirical CDFs from the squared differences, average over grid points, scale pairs and original samples, and take the square root.
For each pair, the simultaneous intervals are $H_n(t_j)\pm\sqrt n\,c_{.95}\hat s_j$, where $\hat s_j$ is the bootstrap standard deviation before the CDF rescaling and $c_{.95}$ is the bootstrap $0.95$ quantile of the maximum of the two absolute bootstrap statistics divided by their respective $\hat s_j$.
Joint coverage averages the indicator that both intervals contain their targets $\mathbb E_fH_n(t_j)$ over scale pairs and original samples.

The methods share $320$ original samples in $d=1$ and $128$ in $d=2$, and each uses $1{,}600$ and $800$ evaluation resamples per original sample, respectively.
We compute the conditional centres using occupancy probabilities or numerical integration in $d=1$ and estimate them from $3{,}072$ additional resamples per original sample in $d=2$.
The reference CDFs use $160{,}000$ independent samples in $d=1$ and $32{,}000$ in $d=2$.
Sampling moments, including the means used to assess coverage in $d=2$, are computed directly where available and otherwise estimated from separate draws.


\begin{table}[!ht]
\centering
\caption{Joint CDF errors and coverage of nominal $95\%$ simultaneous intervals.
Both count corrections use $m=\lfloor n^{2/3}\rfloor$.}
\label{tab:joint-bootstrap-comparison}
\small
\begin{tabular*}{\linewidth}{@{\extracolsep{\fill}}clrcccccc@{}}
\toprule
& & & \multicolumn{3}{c}{Joint CDF RMSE (pp)}
    & \multicolumn{3}{c}{Joint coverage (\%)} \\
\cmidrule(lr){4-6}\cmidrule(lr){7-9}
$d$ & Density & $n$
    & Expected & Realised & Smoothed
    & Expected & Realised & Smoothed \\
\midrule
$1$ & Uniform & $400$ & $2.87$ & $1.20$ & $1.59$ & $93.8$ & $93.1$ & $94.1$ \\
 &  & $1{,}600$ & $1.79$ & $0.57$ & $0.86$ & $96.1$ & $95.8$ & $96.4$ \\
 &  & $6{,}400$ & $1.11$ & $0.28$ & $0.48$ & $95.0$ & $94.7$ & $95.5$ \\
\addlinespace[0.7ex]
 & Cosine & $400$ & $2.73$ & $1.37$ & $1.39$ & $93.9$ & $93.6$ & $95.3$ \\
 &  & $1{,}600$ & $1.66$ & $0.54$ & $0.79$ & $96.4$ & $96.1$ & $95.9$ \\
 &  & $6{,}400$ & $1.05$ & $0.39$ & $0.40$ & $95.2$ & $94.8$ & $94.8$ \\
\midrule
$2$ & Uniform & $400$ & $3.38$ & $1.39$ & $1.80$ & $98.4$ & $97.3$ & $97.3$ \\
 &  & $1{,}600$ & $2.18$ & $0.94$ & $1.35$ & $94.1$ & $93.8$ & $94.1$ \\
 &  & $6{,}400$ & $1.45$ & $0.68$ & $0.88$ & $93.0$ & $92.6$ & $93.0$ \\
\addlinespace[0.7ex]
 & Cosine & $400$ & $2.78$ & $1.48$ & $2.08$ & $97.3$ & $96.1$ & $96.9$ \\
 &  & $1{,}600$ & $1.81$ & $1.00$ & $1.31$ & $94.1$ & $93.4$ & $94.5$ \\
 &  & $6{,}400$ & $1.24$ & $0.38$ & $0.73$ & $96.5$ & $95.3$ & $95.3$ \\
\bottomrule
\end{tabular*}
\end{table}

The realised-count correction gives the smallest RMSE point estimate in all twelve designs.
For one-dimensional uniform samples, its RMSE falls from $1.20$ to $0.28$ percentage points as $n$ increases from $400$ to $6{,}400$.
Within each design, coverage estimates differ by at most $1.7$ percentage points, with Monte Carlo standard errors of $0.9$--$1.8$ percentage points.

\section{Concluding remarks}
\label{sec:conclusion}

For the zeroth Betti curve, both count corrections to the ordinary bootstrap leave a correlation error at pairs of scales $(t,2t)$ for sufficiently small fixed $t$, even after exact matching of the marginal variances.

When $m\to\infty$ and $m/n\to0$, the expected fraction of shared points tends to zero and fluctuations in the distinct count become negligible on the $\sqrt m$ scale.
Both corrections then consistently estimate the joint sampling law at any fixed finite set of positive scales.

In our simulations, the realised-count $m$-out-of-$n$ bootstrap gave the smallest joint CDF RMSE estimates in all twelve designs, with simultaneous coverage comparable to that of Gaussian smoothing.
It remains open whether a different correction can consistently recover these joint laws while retaining $n$ draws with replacement from the empirical distribution.

\appendix
\setcounter{equation}{0}
\renewcommand{\theequation}{A.\arabic{equation}}
\renewcommand{\theHequation}{appendix.\arabic{equation}}
\numberwithin{lemma}{section}
\numberwithin{proposition}{section}
\setcounter{table}{0}
\setcounter{figure}{0}
\renewcommand{\thetable}{A\arabic{table}}
\renewcommand{\thefigure}{A\arabic{figure}}
\renewcommand{\theHtable}{appendix.\arabic{table}}
\renewcommand{\theHfigure}{appendix.\arabic{figure}}

\section*{Appendix}
\label{page:appendix-start}
\addcontentsline{toc}{section}{Appendix}

\section{Proof for the expected-count correction}
\label{sec:general-proof}

The limits in $n$ are for fixed $f$ and fixed scales, as in Theorem~\ref{thm:general}.
For a finite set $S$, put $D_r(S)=|S|-\beta_0(S;r)$.
If $x\notin S$ meets $k$ components of the distance-$r$ graph on $S$, then
\begin{equation}
\beta_0(S\cup\{x\};r)-\beta_0(S;r)=1-k,
\qquad
D_r(S\cup\{x\})-D_r(S)=k.
\end{equation}
One neighbour per component gives $k$ disjoint radius-$r/2$ balls inside the radius-$3r/2$ ball about $x$. Hence
\begin{equation}
k v_d(r/2)^d\le v_d(3r/2)^d,
\qquad
|\beta_0(S\cup\{x\};r)-\beta_0(S;r)|\le 3^d.
\end{equation}
A duplicate leaves the count unchanged, and one replacement costs at most $2\cdot3^d$.
For $r=t(qn)^{-1/d}$ and selected locations $S^*$,
\begin{equation}
H_n^*(t)=K-D_r(S^*).
\end{equation}
A replacement changes $D_r(S^*)$ only if a deleted or inserted location has a distinct original point within distance $r$.
Independence of labels and locations bounds this probability by $2(n-1)Mv_dr^d$. Conditional Efron--Stein \citep{EfronStein1981} gives
\begin{equation}
\mathbb E_f\operatorname{var}^*\{D_r(S^*)\}
\le \frac n2(2\cdot3^d)^2\,2(n-1)Mv_dr^d
\le4\cdot9^d Mv_d(n/q)t^d.
\end{equation}
With $Z_n=(K-\mathbb EK)/\sqrt{qn}$ and $\mathbb E^*K=\mathbb EK$,
\begin{equation}
\label{eq:occupancy-root-approx}
\begin{aligned}
&G_n^*(t)=Z_n-\frac{D_r(S^*)-\mathbb E^*D_r(S^*)}{\sqrt{qn}},\\
&\mathbb E_f\mathbb E^*|G_n^*(t)-Z_n|^2\le C_{d,M}t^d .
\end{aligned}
\end{equation}
For $a_n=(1-1/n)^n$ and $b_n=(1-2/n)^n$, the occupancy indicators give
\begin{equation}
\label{eq:occupancy-exact}
\begin{aligned}
\mathbb EK=n(1-a_n),\quad \operatorname{var}(K)=na_n(1-a_n)+n(n-1)(b_n-a_n^2).
\end{aligned}
\end{equation}
Expansion gives $\operatorname{var}(Z_n)\to\alpha$ as in \eqref{eq:occupancy}.
Since $\mathbb E^*G_n^*(t)=\mathbb E^*Z_n=0$, Cauchy--Schwarz in \eqref{eq:occupancy-root-approx} gives
\begin{equation}
B_n(t,s)=\operatorname{var}(Z_n)
+O_{d,M}(t^{d/2}+s^{d/2}+t^{d/2}s^{d/2}).
\end{equation}

For the sampling covariance, let $E_n(t)$ be the number of unordered edges and $R_n(t)$ the cycle rank, so
\begin{equation}
H_n(t)=n-E_n(t)+R_n(t).
\end{equation}
Inserting a point with $N$ neighbours in $k$ components adds $N-k$ to the cycle rank.
Given the inserted point $x$, $N$ is binomial with success probability at most $Mv_dt^d/n$, so
\begin{equation}
\begin{aligned}
(N-k)^2\le N^2\mathbf1\{N\ge2\}\le2N(N-1),\quad \mathbb E_f\{N(N-1)\mid x\}\le (Mv_dt^d)^2 .
\end{aligned}
\end{equation}
The squared replacement change is bounded by twice the sum of the two squared insertion changes. Efron--Stein therefore gives
\begin{equation}
\label{eq:cycle-rank-bound}
\begin{aligned}
\operatorname{var}_f\{R_n(t)\}\le4(Mv_d)^2nt^{2d},\quad \left\|G_n(t)+\frac{E_n(t)-\mathbb E_fE_n(t)}{\sqrt n}\right\|_2\le2Mv_dt^d .
\end{aligned}
\end{equation}
Put $p_t(x)=\mathbb P_f\{|X-x|\le tn^{-1/d}\}$ and $\bar p_t=\mathbb E_fp_t(X)$.
The two terms below count equal edges and pairs with one common vertex, respectively.
\begin{equation}
\label{eq:edge-covariance}
\begin{aligned}
&\frac1n\operatorname{cov}_f\{E_n(t),E_n(s)\}
=\frac{n-1}{2}(\bar p_{\min(t,s)}-\bar p_t\bar p_s)\\
&\qquad \qquad \qquad \qquad \qquad \,\,\,+(n-1)(n-2)\operatorname{cov}_f\{p_t(X),p_s(X)\}.
\end{aligned}
\end{equation}
Since $np_t(x)\to v_dt^df(x)$ at interior $x$ and $np_t(x)\le Mv_dt^d$, dominated convergence yields
\begin{equation}
\label{eq:edge-limit}
\frac1n\operatorname{cov}_f\{E_n(t),E_n(s)\}
\longrightarrow
\tfrac12v_dm_2\min(t,s)^d+v_d^2\operatorname{var}_f\{f(X)\}t^ds^d.
\end{equation}
For $t,s\in\{\varepsilon,2\varepsilon\}$, apply Cauchy--Schwarz to the edge--cycle and cycle--cycle terms in \eqref{eq:cycle-rank-bound}. Using $1\le m_2\le M$ and $\operatorname{var}_f\{f(X)\}\le M^2$ in \eqref{eq:edge-limit} gives
\begin{equation}
\begin{aligned}
&S_n(t,s)-n^{-1}\operatorname{cov}_f\{E_n(t),E_n(s)\}=O_{d,M}(\varepsilon^{3d/2})+O_{d,M}(\varepsilon^{2d})+o(1),\\
&S_n(t,s)=\tfrac12v_dm_2\min(t,s)^d
          +O_{d,M}(\varepsilon^{3d/2})+o(1).
\end{aligned}
\end{equation}
Together with the bootstrap expansion, this proves \eqref{eq:small-covariances} and yields
\begin{equation}
\liminf_{n\to\infty}\{B_n(\varepsilon,\varepsilon)-S_n(\varepsilon,\varepsilon)\}
\ge\alpha-C_{d,M}\varepsilon^{d/2}>0
\end{equation}
for sufficiently small $\varepsilon$.

The replacement bounds for an observation and for an index draw, respectively, give bounded-differences tails \citep{McDiarmid1989}. Integrating them yields
\begin{equation}
\label{eq:fourth-fixed}
\mathbb E_f|G_n(t)|^4\le C_d,\qquad
\mathbb E^*|G_n^*(t)|^4\le C_d,
\end{equation}
the latter uniformly in the original sample.
At $t=\varepsilon$, consistency would give convergence in probability, and hence in mean by boundedness, of the difference in expectations of $z\mapsto\min(z^2,R^2)$ for each fixed $R$.
For either statistic $Z$, the truncation error under its unconditional law satisfies
\begin{equation}
0\le\mathbb E Z^2-\mathbb E\min(Z^2,R^2)\le R^{-2}\mathbb E Z^4.
\end{equation}
Taking $n\to\infty$ and then $R\to\infty$, \eqref{eq:fourth-fixed} and the zero means force $B_n(\varepsilon,\varepsilon)-S_n(\varepsilon,\varepsilon)\to0$, contradicting \eqref{eq:variance-gap}.

\section{Proof for the realised-count correction}
\label{sec:per-k-proof}
\label{sec:per-k-general-proof}

\noindent\textit{Local covariance of the add-one costs.}
Given $X=x$ with $X$ drawn from $f$, let $\mathcal P_0,\mathcal P_1,\mathcal P_2$ be independent homogeneous Poisson processes on $\mathbb R^d$ of intensities $uf(x),(1-u)f(x),(1-u)f(x)$, $0\le u\le1$.
Let $\Delta_t(P)$ be one minus the number of components of the distance-$t$ graph on $P$ meeting the closed radius-$t$ ball about the origin, and set
\begin{equation}
h_{f,d}(u;t,s)=\operatorname{cov}\{\Delta_t(\mathcal P_0\cup\mathcal P_1),
                                    \Delta_s(\mathcal P_0\cup\mathcal P_2)\},
\end{equation}
averaging over $X$ and the Poisson processes. For finite $P$ with $0\notin P$, $\Delta_t(P)$ is the change on adding the origin. Poisson count laws and conditional uniform locations make finite-window costs measurable in $u$. Packing and finite paths give, for locally finite $P$,
\begin{equation}
|\Delta_t(P)|\le 3^d,\qquad \Delta_t(P\cap[-R,R]^d)\longrightarrow\Delta_t(P)
\quad(R\to\infty).
\end{equation}
Bounded convergence makes $h_{f,d}$ measurable. The Poisson graph has at most one infinite component almost surely by Boolean-model uniqueness for radius-$r/2$ balls ($d\ge2$) \citep[Theorem~3.6]{MeesterRoy1996} or gaps longer than $r$ in both directions ($d=1$). Finitely many marks preserve uniqueness by finite degree, even with mutual edges omitted. For disconnected vertices, enclose a finite component $C$ in $W$ with
\begin{equation}
\operatorname{dist}(C,\mathbb R^d\setminus W)>r.
\end{equation}
A finite path witnesses connection. Include the radius-$r$ ball and all pair witnesses, omitting the direct edge in both tests for marks at distance $r$.
At interior $x$, for any fixed window $W$ in $m^{1/d}$-scaled coordinates and $k_m$ independent draws with $k_m/m\to a\ge0$,
\begin{equation}
k_m\int_{x+m^{-1/d}W} f(y)\,dy \longrightarrow af(x)|W|,
\qquad
\frac{f(x+m^{-1/d}z)}{\int_W f(x+m^{-1/d}y)\,dy}
\longrightarrow \frac1{|W|}\quad (af(x)>0).
\end{equation}
The binomial count converges in total variation to its Poisson limit by the displayed mean and success probability $O(m^{-1})$. The conditional density converges uniformly if $af(x)>0$ and the window is asymptotically empty otherwise. For distinct fixed anchors $x_i$, the shrinking windows $x_i+m^{-1/d}W_i$ are eventually disjoint, and their counts $N_{m,i}$ satisfy the multinomial Poisson limit in total variation,
\begin{equation}
\mathcal L(N_{m,1},\ldots,N_{m,k})
\longrightarrow\bigotimes_{i=1}^k\operatorname{Pois}\{af(x_i)|W_i|\}.
\end{equation}
Total variation couples the configurations in fixed windows with agreement probability tending to one.
The margin excludes edges from the finite component to the exterior, and random distances avoid $r$ almost surely, so both witnesses persist under small perturbations. With windows $[-R,R]^d$,
\begin{equation}
\lim_{R\to\infty}\limsup_{m\to\infty}
\mathbb P(\text{disagreement of add-one costs or disconnection indicators})=0,
\end{equation}
since the windows eventually enclose the witnesses. Apply bounded convergence over anchors.

\noindent\textit{Covariance of samples with shared labels.}
Take samples of sizes $m,\ell$ sharing $j$ labels, with iid $f$-locations across labels. Let $m,\ell\to\infty$, $\ell/m\to1$ and $j/m\to p\in[0,1]$.
Let $\mathcal F_i$ reveal the first $i$ shared locations, with $\mathcal F_0$ trivial, and put
\begin{equation}
D_{m,i}(t)=\mathbb E_f\{H_m(t)\mid\mathcal F_i\}
           -\mathbb E_f\{H_m(t)\mid\mathcal F_{i-1}\},\qquad 1\le i\le j,
\end{equation}
with $D_{\ell,i}(s)$ defined analogously and the counts using radii $tm^{-1/d},s\ell^{-1/d}$. Conditional independence given $\mathcal F_j$ and martingale orthogonality give
\begin{equation}
\label{eq:per-k-general-martingale}
\begin{aligned}
\operatorname{cov}_f\{H_m(t),H_\ell(s)\}
 &=\operatorname{cov}_f\bigl[\mathbb E_f\{H_m(t)\mid\mathcal F_j\},
                              \mathbb E_f\{H_\ell(s)\mid\mathcal F_j\}\bigr]\\
 &=\sum_{i=1}^j\mathbb E_f\{D_{m,i}(t)D_{\ell,i}(s)\}.
\end{aligned}
\end{equation}

$D_{m,i}(t)$ is the expectation given $\mathcal F_i$ of the original count minus the count with location $i$ independently replaced. For the product, use independent replacements and copies of all unrevealed locations, including shared ones. Each difference compares add-one costs on one background. Along $i/m\to u$,
\begin{equation}
(i-1)/m\longrightarrow u,\qquad
(m-i)/m,\,(\ell-i)/m\longrightarrow 1-u,\qquad
s(m/\ell)^{1/d}\longrightarrow s.
\end{equation}
At the shared anchor the three groups give the processes defining $h_{f,d}$. At distinct anchors the Poisson limits are independent given the anchors, which are independent draws from $f$. Thus the three distinct-anchor terms in the expansion have the same limit with signs $-,-,+$, and
\begin{equation}
\begin{aligned}
\mathbb E_f\{D_{m,i}(t)D_{\ell,i}(s)\}
&\longrightarrow
\mathbb E\{\Delta_t(\mathcal P_0\cup\mathcal P_1)\Delta_s(\mathcal P_0\cup\mathcal P_2)\}\\
&\quad-\mathbb E\{\Delta_t(\mathcal P_0\cup\mathcal P_1)\}
         \mathbb E\{\Delta_s(\mathcal P_0\cup\mathcal P_2)\}
 =h_{f,d}(u;t,s).
\end{aligned}
\end{equation}
The bound $2\cdot3^d$ on each replacement makes the summands in \eqref{eq:per-k-general-martingale} uniformly bounded. After division by $m$ the sum integrates the step function with summand $i$ on $((i-1)/m,i/m]$ and zero past $j/m$. Dominated convergence and $\ell/m\to1$ yield
\begin{equation}
\label{eq:per-k-general-overlap}
\frac{\operatorname{cov}_f\{H_m(t),H_\ell(s)\}}{\sqrt{m\ell}}
\longrightarrow \int_0^p h_{f,d}(u;t,s)\,du.
\end{equation}
For $p=0$ there are $o(m)$ bounded summands. Taking $m=\ell=j$ gives the sampling limit in \eqref{eq:per-k-general-limits}.

\noindent\textit{Random resample size and conditional centring.}
Set $r_m=tm^{-1/d}$, $a_m=\mathbb E_f H_m(t)$ and $\mu_m(t)=a_m/m$. On nested samples,
\begin{equation}
\begin{aligned}
a_{m+1}-a_m=&\mathbb E_f\{\beta_0(X_{1:m+1};r_m)-\beta_0(X_{1:m};r_m)\}\\
&+\mathbb E_f\{\beta_0(X_{1:m+1};r_{m+1})-\beta_0(X_{1:m+1};r_m)\}.
\end{aligned}
\end{equation}
The first term converges by the local add-one limit. The second is the expected number of edges of length in $(r_{m+1},r_m]$ joining distinct components when inserted in length order. Distances are distinct almost surely. For endpoints $x,x+\rho\theta$, let $p_m(x,\rho,\theta)$ average disconnection at radius $\rho$ over the other $m-1$ points, with the direct edge omitted. Extending $f$ by zero, the second term is
\begin{equation}
\label{eq:per-k-general-shell}
\binom{m+1}{2}\int_{[0,1]^d}\int_{\mathbb S^{d-1}}\int_{r_{m+1}}^{r_m}
f(x)f(x+\rho\theta)p_m(x,\rho,\theta)\rho^{d-1}\,d\rho\,d\theta\,dx.
\end{equation}
The sphere integral sums over two directions when $d=1$. With $z=(\rho^d-r_{m+1}^d)/(r_m^d-r_{m+1}^d)$,
\begin{equation}
r_m^d-r_{m+1}^d=\frac{t^d}{m(m+1)},\qquad
\binom{m+1}{2}\rho^{d-1}d\rho=\frac{t^d}{2d}\,dz,\qquad m^{1/d}\rho\longrightarrow t.
\end{equation}
The two-anchor limit and bounded convergence give convergence of \eqref{eq:per-k-general-shell}. Hence $a_{m+1}-a_m\to\mu_{f,d}(t)$ for a finite $\mu_{f,d}(t)$. Averaging the increments gives $\mu_m(t)\to\mu_{f,d}(t)$ and
\begin{equation}
\label{eq:per-k-general-mean-increment}
(m+1)\{\mu_{m+1}(t)-\mu_m(t)\}=a_{m+1}-a_m-\mu_m(t)\longrightarrow0.
\end{equation}

Write $Y_n(t)=H_n^\dagger(t)/K$ and $m_n=\lfloor qn\rfloor$. Given $K=m$, the selected labels form a uniform $m$-subset and their locations have the unconditional law of an iid $m$-sample.
For any fixed $p\ge2$ and $c\in(0,q)$, bounded differences for the draws and $\mathbb EK=qn+O(1)$ give
\begin{equation}
\|K-qn\|_p=O(\sqrt n),\qquad \mathbb P(K<cn)\le C e^{-n/C}.
\end{equation}
Here $L^p$ norms average over locations and resampling draws. Telescoping \eqref{eq:per-k-general-mean-increment} on $\{K\ge cn\}$, with a deterministic uniform $o(1)$, gives
\begin{equation}
\begin{aligned}
\|\mu_K(t)-\mu_{m_n}(t)\|_p
&\le o(1)n^{-1}\|K-m_n\|_p+\mathbb P(K<cn)^{1/p}\\
&=o(n^{-1/2}),
\end{aligned}
\end{equation}
where $0\le\mu_m(t)\le1$ controls the exceptional event. Bounded differences for the locations give $\|H_m(t)/m-\mu_m(t)\|_p=O(m^{-1/2})$. Conditioning on $K$, using $0\le Y_n(t)\le1$ and applying conditional Jensen's inequality then give
\begin{equation}
\label{eq:per-k-moments}
\begin{aligned}
&\|Y_n(t)-\mu_{m_n}(t)\|_p\le\|Y_n(t)-\mu_K(t)\|_p+\|\mu_K(t)-\mu_{m_n}(t)\|_p=O(n^{-1/2}),\\
&\|Y_n(t)-\mathbb E^*Y_n(t)\|_p\le 2\|Y_n(t)-\mu_{m_n}(t)\|_p=O(n^{-1/2}).
\end{aligned}
\end{equation}
Thus both $Y_n(t)$ and $H_n(t)/n$ converge in squared mean to $\mu_{f,d}(t)$.

Put $\widetilde G_n(t)=\sqrt{qn}\{Y_n(t)-\mathbb E^*Y_n(t)\}$. Using H\"older's inequality, \eqref{eq:per-k-moments} and conditional Jensen with $\mathbb E^*\widetilde G_n(t)=0$ gives
\begin{equation}
\label{eq:per-k-root-replacement}
\begin{aligned}
&\|G_n^\dagger(t)-\widetilde G_n(t)\|_p\le \frac{\|K-qn\|_{2p}}{\sqrt{qn}}\,
        \|Y_n(t)-\mathbb E^*Y_n(t)\|_{2p}=O(n^{-1/2}),\\
&\|\mathbb E^*G_n^\dagger(t)\|_2\le \|G_n^\dagger(t)-\widetilde G_n(t)\|_2=O(n^{-1/2}).
\end{aligned}
\end{equation}
Fourth moments are bounded by \eqref{eq:per-k-moments}--\eqref{eq:per-k-root-replacement} for the bootstrap and by bounded differences for $G_n(t)$.
Let $Y'_n(s)$ use a second conditionally independent resample, with $L$ distinct labels and $J$ common labels. Each count changes by at most two per draw, so bounded differences give
\begin{equation}
\begin{aligned}
&\mathbb EK=\mathbb EL=qn+O(1),\qquad
\mathbb EJ=n\{1-(1-1/n)^n\}^2,\\
&(K/n,L/n,J/n)\longrightarrow(q,q,q^2)
\end{aligned}
\end{equation}
with exponentially small probabilities outside fixed neighbourhoods. Conditional independence gives $\operatorname{cov}\{Y_n(t),Y'_n(s)\}=\operatorname{cov}\{\mathbb E^*Y_n(t),\mathbb E^*Y_n(s)\}$. Thus total covariance gives
\begin{equation}
\label{eq:per-k-total-covariance}
\mathbb E_f\operatorname{cov}^*\{\widetilde G_n(t),\widetilde G_n(s)\}
=qn\bigl[\operatorname{cov}\{Y_n(t),Y_n(s)\}-\operatorname{cov}\{Y_n(t),Y'_n(s)\}\bigr].
\end{equation}
For one resample, conditioning on the labels gives
\begin{equation}
\begin{aligned}
qn\operatorname{cov}\{Y_n(t),Y_n(s)\}
&=\mathbb E\{(qn/K)S_K(t,s)\}
 +qn\operatorname{cov}\{\mu_K(t),\mu_K(s)\}\\
&\longrightarrow\Sigma_{f,d}(t,s).
\end{aligned}
\end{equation}
The mean term tends to zero by the bound on $\|\mu_K-\mu_{m_n}\|_2$ at each scale. For two resamples the conditional means have zero covariance by independence of $K$ and $L$. With the location covariance evaluated on samples of sizes $K,L$ sharing $J$ labels,
\begin{equation}
\begin{aligned}
qn\operatorname{cov}\{Y_n(t),Y'_n(s)\}
&=\mathbb E\left\{\frac{qn}{\sqrt{KL}}\,
                  \frac{\operatorname{cov}_f\{H_K(t),H_L(s)\}}{\sqrt{KL}}\right\}\\
&\longrightarrow \int_0^q h_{f,d}(u;t,s)\,du.
\end{aligned}
\end{equation}
In both limits, the normalised location covariances are bounded by packing and Cauchy--Schwarz. The event $\min(K,L)<cn$ contributes $O(n)$ times its exponentially small probability. On the complement, \eqref{eq:per-k-general-overlap} applies since $J/K\to q$, $L/K\to1$ and $qn/\sqrt{KL}\to1$.
By Cauchy--Schwarz and conditional Jensen, the $L^2$ replacement in \eqref{eq:per-k-root-replacement} preserves the limit in \eqref{eq:per-k-total-covariance}. Subtracting the two limits proves
\begin{equation}
B_n^\dagger(t,s)\longrightarrow
\Sigma_{f,d}(t,s)-\int_0^q h_{f,d}(u;t,s)\,du
=\int_q^1 h_{f,d}(u;t,s)\,du.
\end{equation}

\noindent\textit{Strict covariance loss and inconsistency.}
For $0<t_1<\cdots<t_b$, let $F_m=\sum_{k=1}^b c_k H_m(t_k)$ with a fixed nonzero coefficient vector and let $\sigma^2$ be its limiting variance per point. By conditional independence given $(X,\mathcal P_0)$,
\begin{equation}
\sum_{k,l=1}^b c_kc_l h_{f,d}(u;t_k,t_l)
=\operatorname{var}\left[\mathbb E\left\{\sum_{k=1}^b c_k
 \Delta_{t_k}(\mathcal P_0\cup\mathcal P_1)\,\middle|\,X,\mathcal P_0\right\}\right]\ge0.
\end{equation}
As $u\uparrow1$, thinning one full process and adding an independent missing process for the second copy makes both configurations agree on each fixed window with probability tending to one. The local witnesses and packing bound therefore give the limit of this integrand,
\begin{equation}
\sum_{k,l=1}^b c_kc_l h_{f,d}(u;t_k,t_l)
\longrightarrow \operatorname{var}\left\{\sum_{k=1}^b c_k
 \Delta_{t_k}(\mathcal P_0)\right\}\bigg|_{u=1}>0.
\end{equation}
For $f(x)>0$, an empty radius-$t_b$ ball and a single point in it at distance in $(t_{j-1},t_j]$ both have positive probability. Their values differ by $\sum_{k=j}^b c_k\ne0$ for some $j$, with $t_0=0$, so $\sigma^2>0$.
For two independent uniform subsets $S,S'$ of size $m=\lfloor qn\rfloor$ given $X_{1:n}$, the overlap is hypergeometric, with
\begin{equation}
\mathbb E\left(\frac{|S\cap S'|}{m}\right)=\frac mn,
\qquad
\operatorname{var}\left(\frac{|S\cap S'|}{m}\right)\le\frac1m.
\end{equation}
Thus $|S\cap S'|/m\to q$ in probability. Conditional independence and \eqref{eq:per-k-general-overlap} give
\begin{equation}
\begin{aligned}
\frac1m\operatorname{var}_f\bigl(\mathbb E_S\{F_m(X_S)\mid X_{1:n}\}\bigr)
&=\frac1m\operatorname{cov}\{F_m(X_S),F_m(X_{S'})\}\\
&\longrightarrow \sum_{k,l=1}^b c_kc_l\int_0^q h_{f,d}(u;t_k,t_l)\,du,
\end{aligned}
\end{equation}
using the uniform covariance bound from packing. Let $A_{m,j}$ be the total order-$j$ Hoeffding variance of $F_m$ on an iid $m$-sample \citep{Hoeffding1948}. Each $j$-tuple is selected with probability $(m)_j/(n)_j$, with $(a)_j$ denoting the falling factorial. Orthogonality gives
\begin{equation}
\label{eq:per-k-general-weights}
\begin{aligned}
\operatorname{var}_f\bigl(\mathbb E_S\{F_m(X_S)\mid X_{1:n}\}\bigr)
=\sum_{j=1}^m\left\{\frac{(m)_j}{(n)_j}\right\}^{\!2}
 \frac{\binom nj}{\binom mj}A_{m,j}=\sum_{j=1}^m\frac{(m)_j}{(n)_j}A_{m,j}.
\end{aligned}
\end{equation}
Since $F_m(X_S)$ has the sampling law of $F_m$ and $(m)_j/(n)_j\le m/n$, total variance gives
\begin{equation}
\label{eq:subset-identity-v6}
\begin{aligned}
\mathbb E_f\operatorname{var}_S(F_m(X_S)\mid X_{1:n})
 =\sum_{j=1}^m\left\{1-\frac{(m)_j}{(n)_j}\right\}A_{m,j}\ge(1-m/n)\operatorname{var}_f(F_m).
\end{aligned}
\end{equation}
Let $F_m^{(i)}$ be the statistic with observation $i$ replaced by an independent copy. By degeneracy and orthogonality, each order-$j$ term contributes to the replacement sum once per index. Hence the packing bound gives
\begin{equation}
\label{eq:per-k-general-orders}
\sum_{j=1}^m jA_{m,j}
=\frac12\sum_{i=1}^m\mathbb E_f(F_m-F_m^{(i)})^2
\le C m.
\end{equation}
Choose fixed $b_0$ with $C/(b_0+1)<\sigma^2/4$. As $m^{-1}\operatorname{var}_f(F_m)\to\sigma^2$,
\begin{equation}
\sum_{j>b_0}A_{m,j}\le \frac{Cm}{b_0+1},\qquad
\sum_{j\le b_0}A_{m,j}\ge m\sigma^2/2
\end{equation}
for all large $m$. The weights in \eqref{eq:per-k-general-weights} tend to $q^j>0$ for fixed $j$ and are at most $m/n$. Thus
\begin{equation}
0<\sum_{k,l=1}^b c_kc_l\int_0^q h_{f,d}(u;t_k,t_l)\,du\le q\sigma^2.
\end{equation}
Subtracting from $\sigma^2$ proves strict covariance loss and the lower bound $(1-q)\sigma^2$.

For $m\le n$ draws with replacement, suppose $q_n=\mathbb EK/n=1-(1-1/n)^m$ is bounded away from zero. The same bounds hold with $nq_n$ in place of $nq$. Along a subsequence with $q_n\to q_\infty>0$, bounded differences give $(K/n,L/n,J/n)\to(q_\infty,q_\infty,q_\infty^2)$, so the limiting average conditional variance at $t$ is
\begin{equation}
\int_{q_\infty}^1 h_{f,d}(u;t,t)\,du
<\Sigma_{f,d}(t,t).
\end{equation}
Every subsequence has a further subsequence with $q_n\to q_\infty>0$, so the variance deficit has a positive lower limit.

At fixed $t>0$, the fourth-moment bounds and the truncation argument in Appendix~\ref{sec:general-proof} would force agreement of the second moments under consistency. Yet \eqref{eq:per-k-root-replacement} gives
\begin{equation}
\mathbb E_f\mathbb E^*\{G_n^\dagger(t)^2\}-\mathbb E_f\{G_n(t)^2\}
=B_n^\dagger(t,t)-S_n(t,t)+\|\mathbb E^*G_n^\dagger(t)\|_2^2
\longrightarrow B_{f,d}^\dagger(t,t)-\Sigma_{f,d}(t,t)<0,
\end{equation}
a contradiction.

\section{One-dimensional covariance calculations}
\label{sec:interval-proof}
Let $f$ be a bounded Lipschitz density on $[0,1]$.
Write $\Sigma_f=\Sigma_{f,1}$ and $B_f^\dagger=B_{f,1}^\dagger$.
For $f\equiv1$, use $\Sigma$ as in \eqref{eq:sigma} and replace the subscript $f$ by $1$ on the other kernels.

\subsection{Sampling and expected-count covariances}

For $a=\min(u,v)$, $b=\max(u,v)$ and $0<p\le1$, set
\begin{equation}
\label{eq:cross-kernel}
C_p(u,v)=e^{-u-v}\left[p e^{pa}+(1-p)\left\{\frac{2(e^{pa}-1)}p+(b-a)e^{pa}\right\}-u-v\right],
\end{equation}
with its continuous value at $p=0$.
With $\delta(u)=(1-u)e^{-u}$ and $A_f(t)=\int_0^1 f(x)\delta(tf(x))\,dx$, the covariance limits are
\begin{equation}
\label{eq:interval-kernels}
\begin{aligned}
&\Sigma_f(t,s)=\int_0^1 f(x)C_1(tf(x),sf(x))\,dx-A_f(t)A_f(s),\\
&B_f(t,s)=\Sigma_f(t,s)-\int_0^1 f(x)C_q(tf(x),sf(x))\,dx
+(q+\alpha)A_f(t)A_f(s).
\end{aligned}
\end{equation}

For an iid $m$-sample, let $H_m(u)$ count components at distance $u/m$ and put $p_r(x)=\int_x^{\min(1,x+r)} f(z)\,dz$.
Count the left endpoint of each spacing longer than $u/m$ and the rightmost observation \citep{Pyke1965} to obtain
\begin{equation}
\label{eq:anchor-mean}
\begin{aligned}
&H_m(u)=\sum_{i=1}^m\mathbf1\{X_h\notin(X_i,\min(1,X_i+u/m)]\text{ for all }h\ne i\},\\
&\frac{\mathbb E_fH_m(u)}m=\int_0^1 f(x)\{1-p_{u/m}(x)\}^{m-1}\,dx=\mu_f(u)+O(m^{-1}),\\
&\mu_f(u)=\int_0^1 f(x)e^{-uf(x)}\,dx.
\end{aligned}
\end{equation}
The error is uniform on compact scale sets by boundedness and Lipschitz continuity, which give
\begin{equation}
\begin{aligned}
&p_{u/m}(x)=uf(x)/m+O(m^{-2}) \qquad (x\le 1-u/m),\\
&\{1-p_{u/m}(x)\}^{m-1}=e^{-uf(x)}+O(m^{-1}) \qquad (x\le 1-u/m),\\
&\int_{1-u/m}^1 f(x)\,dx=O(m^{-1}).
\end{aligned}
\end{equation}

The calculation uses overlap in observation labels. For bootstrap methods based on spacings, see \citet{JQ1995,Barbe1997}.
Take samples of sizes $m,l$ with $j$ shared labels and iid locations for distinct labels.
As $m,l\to\infty$, $m/l\to1$ and $j/\sqrt{ml}\to p\in[0,1]$,
\begin{equation}
\label{eq:mixed-limit}
\begin{aligned}
\frac{\operatorname{cov}_f\{H_m(u),H_l(v)\}}{\sqrt{ml}}
&\longrightarrow\Gamma_{f,p}(u,v)\\
&=\int_0^1 f(x)C_p(uf(x),vf(x))\,dx-pA_f(u)A_f(v),
\end{aligned}
\end{equation}
uniformly on compact subsets of positive scales.

To prove \eqref{eq:mixed-limit}, put $r=u/m$, $w=v/l$, $I_x=(x,\min(1,x+r)]$ and $J_y=(y,\min(1,y+w)]$.
For distinct anchors, $a,b\in\{0,1\}$ indicate whether the first and second labels are shared, respectively.
The ordered pair counts $N_{ab}$ and void probabilities $P_{ab}$ are
\begin{equation}
\label{eq:anchor-counts-v6}
\begin{aligned}
&N_{00}=(m-j)(l-j),\quad N_{10}=j(l-j),\quad
  N_{01}=(m-j)j,\quad N_{11}=j(j-1),\\
&P_{ab}(x,y)=\mathbf1\{a=0\text{ or }x\notin J_y\}
                \mathbf1\{b=0\text{ or }y\notin I_x\}\\
&\quad\times\{1-p_r(x)\}^{m-j-1+a}\{1-p_w(y)\}^{l-j-1+b}
 \left\{1-\int_{I_x\cup J_y} f(z)\,dz\right\}^{j-a-b}.
\end{aligned}
\end{equation}
The distinct-anchor contribution is $\sum_{a,b}N_{ab}\iint f(x)f(y)P_{ab}(x,y)\,dx\,dy$, summed over $N_{ab}>0$.
For $j>0$, the common-anchor contribution is
\begin{equation}
\label{eq:shared-anchor-v6}
j\int_0^1 f(x)\{1-p_r(x)\}^{m-j}\{1-p_w(x)\}^{l-j}
\{1-p_{\max(r,w)}(x)\}^{j-1}\,dx.
\end{equation}

Subtract the product of the exact means before discarding boundary terms.
Write $h_r=(1-p_r)^{m-1}$ and $h_w=(1-p_w)^{l-1}$.
Off the strip $-w<y-x<r$, the intervals are disjoint and neither anchor lies in the other's interval, up to null sets. For $N_{ab}>0$, \eqref{eq:anchor-counts-v6} gives
\begin{equation}
\begin{aligned}
\log\frac{P_{ab}(x,y)}{h_r(x)h_w(y)}
=&(a-j)\log\{1-p_r(x)\}+(b-j)\log\{1-p_w(y)\}\\
& +(j-a-b)\log\{1-p_r(x)-p_w(y)\}.
\end{aligned}
\end{equation}
Expand the logarithms and use the counts in \eqref{eq:anchor-counts-v6},
\begin{equation}
\sum_{a,b}N_{ab}=ml-j,\qquad
\sum_{a,b}aN_{ab}=j(l-1),\qquad
\sum_{a,b}bN_{ab}=j(m-1).
\end{equation}
This gives the individual ratio and its weighted sum,
\begin{equation}
\begin{aligned}
&\frac{P_{ab}(x,y)}{h_r(x)h_w(y)}=1+bp_r(x)+ap_w(y)-jp_r(x)p_w(y)+O((m+l)^{-2}),\\
&\sum_{a,b}N_{ab}\frac{P_{ab}(x,y)}{h_r(x)h_w(y)}-ml=-j\{1-mp_r(x)\}\{1-lp_w(y)\}+O(1).
\end{aligned}
\end{equation}
The leading normalised far-anchor term is bounded, so integrating it across the omitted strip of area $O((m+l)^{-1})$ contributes $o(1)$.
Dominated convergence gives the contribution
\begin{equation}
\begin{aligned}
&-\frac{j}{\sqrt{ml}}
  \int_0^1 f(x)h_r(x)\{1-mp_r(x)\}\,dx
  \int_0^1 f(y)h_w(y)\{1-lp_w(y)\}\,dy+o(1)\\
\longrightarrow &-pA_f(u)A_f(v).
\end{aligned}
\end{equation}

For interior $x$ with $f(x)>0$, put $h=\sqrt{ml}f(x)(y-x)$, $z=uf(x)$,
$z'=vf(x)$ and $\ell(h)=|[0,z]\cap[h,h+z']|$.
For fixed $h$ in the strip, eligible pairs eventually have $b=0$ if $h>0$ and $a=0$ if $h<0$. The eligible counts $m(l-j)$ and $(m-j)l$ both have limiting fraction $1-p$ after division by $ml$. Expanding \eqref{eq:anchor-counts-v6} for eligible pairs gives
\begin{equation}
\begin{aligned}
&\log\frac{P_{ab}(x,y)}{h_r(x)h_w(y)}
=j\int_{I_x\cap J_y} f(\xi)\,d\xi+O((m+l)^{-1}),\\
&j\int_{I_x\cap J_y} f(\xi)\,d\xi\longrightarrow p\ell(h),\\
&\frac{\sum_{a,b}N_{ab}P_{ab}(x,y)}{ml h_r(x)h_w(y)}
\longrightarrow (1-p)e^{p\ell(h)}.
\end{aligned}
\end{equation}
The common-anchor term \eqref{eq:shared-anchor-v6} contributes $p e^{-z-z'+p\min(z,z')}$ inside the integral against $f(x)$.
For the distinct anchors, subtract the product of the means and use
\begin{equation}
\label{eq:local-overlap-v6}
\int_{-z'}^z e^{p\ell(h)}\,dh
=\frac{2(e^{p\min(z,z')}-1)}p+|z-z'|e^{p\min(z,z')},
\end{equation}
with the continuous value at $p=0$.
Combining the local terms, with the Jacobian for distinct anchors, gives
\begin{equation}
f(x)e^{-z-z'}\left[p e^{p\min(z,z')}
+(1-p)\int_{-z'}^z e^{p\ell(h)}\,dh-z-z'\right]
=f(x)C_p(z,z').
\end{equation}

In the coordinate $\sqrt{ml}(y-x)$ the strip has bounded width and integrand $O\{f(x)f(y)\}$, also when $f(x)=0$.
The part with an anchor within $O((m+l)^{-1})$ of an endpoint contributes at most
\begin{equation}
O(\sqrt{ml})\,O((m+l)^{-2})=O((m+l)^{-1}).
\end{equation}
The far and local limits give \eqref{eq:mixed-limit}.
The same bounds along convergent scale sequences and continuity of $\Gamma_{f,p}$ give uniformity on compact scale sets.

For the expected-count correction put $N=qn$, so $H_n^*(t)$ given $K=m$ has the law of $H_m(tm/N)$.
By \eqref{eq:anchor-mean} and $\mu_f(t)+t\mu_f'(t)=A_f(t)$, Taylor expansion gives
\begin{equation}
\label{eq:fixed-mean-expansion}
\begin{aligned}
\mathbb E_f\{H_n^*(t)\mid K=m\}
&=m\mu_f(tm/N)+O(1)\\
&=N\mu_f(t)+A_f(t)(m-N)+O\{1+(m-N)^2/n\},
\end{aligned}
\end{equation}
uniformly on $cn\le m\le n$ for fixed $0<c<q$.
Since $\mathbb EK-N=O(1)$, bounded differences give
\begin{equation}
\mathbb P(K<cn)=O(e^{-c'n}),\qquad
\mathbb E|K-N|^4=O(n^2)
\end{equation}
for some $c'>0$.
The remainder is $O(n)$ on $K<cn$ and hence $O(1)$ in $L^2$ overall.
By Cauchy--Schwarz it contributes $o(1)$ to the covariance divided by $N$.

Taking $m=l=j=n$ in \eqref{eq:mixed-limit} gives $\Sigma_f$.
For one resample, total covariance over the locations and index draws, \eqref{eq:mixed-limit} at $p=1$ and \eqref{eq:fixed-mean-expansion} give
\begin{equation}
\label{eq:one-cloud-fixed}
\begin{aligned}
\frac1N\operatorname{cov}\{H_n^*(t),H_n^*(s)\}
&=\Sigma_f(t,s)+A_f(t)A_f(s)\frac{\operatorname{var}(K)}{N}+o(1)\\
&\longrightarrow\Sigma_f(t,s)+\alpha A_f(t)A_f(s),
\end{aligned}
\end{equation}
by \eqref{eq:occupancy}.

Draw a second resample independently given the original sample, and let $L$ be its distinct count and $J$ the overlap.
By bounded differences, $(K/n,L/n,J/n)\to(q,q,q^2)$ in probability, with exponentially small tails outside fixed neighbourhoods. Hence
\begin{equation}
\begin{aligned}
(K/L,J/\sqrt{KL},\sqrt{KL}/N)\xrightarrow{\mathbb P}(1,q,1),\quad (tK/N,sL/N)\xrightarrow{\mathbb P}(t,s).
\end{aligned}
\end{equation}
The conditional location means depend on the independent $K$ and $L$ separately, so their covariance is zero.
Use \eqref{eq:mixed-limit} at scales $tK/N$ and $sL/N$ to obtain
\begin{equation}
\label{eq:two-cloud-fixed}
\frac1N\operatorname{cov}\{H_n^*(t),H_n^{*\prime}(s)\}
\longrightarrow\Gamma_{f,q}(t,s).
\end{equation}
The replacement bound controls the location covariance divided by $\sqrt{ml}$ on $\min(K,L)\ge cn$, and the count bound $n$ controls the exponentially small complement.
These bounds justify averaging both sequential limits over the index draws.
Conditional independence and total covariance give
\begin{equation}
B_n(t,s)=\frac{\operatorname{cov}\{H_n^*(t),H_n^*(s)\}
-\operatorname{cov}\{H_n^*(t),H_n^{*\prime}(s)\}}{N}
\longrightarrow B_f(t,s),
\end{equation}
proving \eqref{eq:interval-kernels} for the root in \eqref{eq:bootstrap}.

\subsection{Realised-count covariance and calibration}
\label{sec:per-k-interval-proof}

By \eqref{eq:mixed-limit} and the mixed-size limit in Appendix~\ref{sec:per-k-general-proof},
$\Gamma_{f,p}(t,s)=\int_0^p h_{f,1}(u;t,s)\,du$ for $0\le p\le1$.
Theorem~\ref{thm:per-k} then gives
\begin{equation}
\label{eq:adaptive-kernel}
\begin{aligned}
B_f^\dagger(t,s)
&=\Sigma_f(t,s)-\Gamma_{f,q}(t,s)\\
&=\Sigma_f(t,s)-\int_0^1 f(x)C_q(tf(x),sf(x))\,dx+qA_f(t)A_f(s).
\end{aligned}
\end{equation}
On any finite grid of distinct positive scales, Theorem~\ref{thm:per-k} gives positive definite sampling and realised-count matrices.
By \eqref{eq:interval-kernels},
\begin{equation}
B_f(t,s)-B_f^\dagger(t,s)=\alpha A_f(t)A_f(s).
\end{equation}
The added rank-one term is positive semidefinite, so the expected-count matrix is positive definite as well.
For $f\equiv1$, the variances at $t=0.5$ are
\begin{equation}
\bigl(\Sigma(0.5,0.5),B_1(0.5,0.5),B_1^\dagger(0.5,0.5)\bigr)
\approx (0.14668,0.10869,0.09455).
\end{equation}
The means in \eqref{eq:anchor-mean} and \eqref{eq:fixed-mean-expansion} and the $O(n^{-1})$ variances from bounded differences give the first two limits below.
The third follows from the proof of Theorem~\ref{thm:per-k}. Thus
\begin{equation}
\frac{H_n(t)}{n},\qquad\frac{H_n^*(t)}{qn},\qquad
\frac{H_n^\dagger(t)}K
\quad\xrightarrow{L^2}\quad\mu_f(t).
\end{equation}

The factorially summable expansion of \eqref{eq:cross-kernel} is absolutely and uniformly convergent for $p\in[0,1]$ and bounded $u,v$.
With $a=\min(u,v)$ and $b=\max(u,v)$ it is
\begin{equation}
\label{eq:per-k-interaction-coefficients}
\begin{aligned}
&C_p(u,v)=p\delta(u)\delta(v)+\sum_{j\ge2}p^j V_j(u,v),\\
&V_j(u,v)=e^{-u-v}\left\{\frac{a^{j-1}(1-b+a)}{(j-1)!}
+\frac{a^j(b-a-2)}{j!}+\frac{2a^{j+1}}{(j+1)!}\right\}.
\end{aligned}
\end{equation}

\begin{proposition}
\label{prop:per-k-calibration}
Under uniform sampling on $[0,1]$, put $b=(e^2-1)/2$.
No parent-measurable multipliers $a_{n,j}\to a_j$ in probability, with finite nonzero deterministic constants $a_j$, make the conditional law of $(a_{n,1}G_n^\dagger(2),a_{n,2}G_n^\dagger(b))$ consistently approximate the sampling law of $(G_n(2),G_n(b))$.
\end{proposition}

\begin{proof}
Using $1+2b=e^2$ in \eqref{eq:sigma} and cancelling the linear term in \eqref{eq:mixed-limit} gives
\begin{equation}
\Gamma_{1,p}(2,b)=\sum_{j\ge2}p^j V_j(2,b),\qquad
\sum_{j\ge2}V_j(2,b)=\Sigma(2,b)=0.
\end{equation}
At $(2,b)$, the coefficients in \eqref{eq:per-k-interaction-coefficients} reduce to
\begin{equation}
\label{eq:per-k-witness-sign}
V_j(2,b)=\frac{e^{-2-b}2^{j-1}}{(j-1)!j(j+1)}
\{(3-b)j^2+(b-5)j+2b\}.
\end{equation}
The polynomial equals $2$ at $j=2$ and $12-4b<0$ at $j=3$.
Its increment $2(3-b)j-2$ is negative since $b>3$.
Using $V_j(2,b)<0$ for $j\ge3$ and $\sum_{j\ge2}V_j(2,b)=0$,
\begin{equation}
\label{eq:per-k-witness-gap}
\begin{aligned}
\Gamma_{1,q}(2,b)
&=\sum_{j\ge3}(q^j-q^2)V_j(2,b)\\
&\ge(q^3-q^2)V_3(2,b)
=\tfrac23(b-3)e^{-2-b}q^2(1-q)>0.
\end{aligned}
\end{equation}
Both marginal variances are positive, and for $q=1-e^{-1}$,
\begin{equation}
B_1^\dagger(2,b)=-\Gamma_{1,q}(2,b)=-0.000937110854488\ldots .
\end{equation}

Fix the multipliers and write $(Z_1,Z_2)$ for the sampling or rescaled bootstrap pair.
The product of coordinates clipped to $[-R,R]$ is bounded Lipschitz, so consistency implies convergence of the clipped moments in probability and in mean.
The fourth-moment bounds give the uniform clipping error
\begin{equation}
\mathbb E\bigl[|Z_1Z_2|\mathbf1\{\max(|Z_1|,|Z_2|)>R\}\bigr]
\le R^{-2}\mathbb E\bigl[|Z_1Z_2|(Z_1^2+Z_2^2)\bigr]=O(R^{-2}),
\end{equation}
The sampling means vanish and the bootstrap conditional means converge to zero in $L^2$.
Letting $n\to\infty$ and then $R\to\infty$ would thus imply
\begin{equation}
0=\Sigma(2,b)=a_1a_2 B_1^\dagger(2,b)\ne0.
\end{equation}

For estimated multipliers put $\boldsymbol a_n=(a_{n,1},a_{n,2})^\top$,
$\boldsymbol a=(a_1,a_2)^\top$ and
$\boldsymbol Z_n=(G_n^\dagger(2),G_n^\dagger(b))^\top$.
Coupling with the same $\boldsymbol Z_n$ bounds the conditional bounded Lipschitz distance between the two rescalings by
\begin{equation}
\min\{2,\|\boldsymbol a_n-\boldsymbol a\|\mathbb E^*\|\boldsymbol Z_n\|\}
=o_P(1),
\end{equation}
since $\mathbb E^*\|\boldsymbol Z_n\|=O_P(1)$ by the moment bound.
The triangle inequality reduces this case to the fixed multipliers.
\end{proof}

\section{Proof of the variance-matching result}
\label{sec:calibration-proof}

For Theorem~\ref{thm:diagonal}, put $A=v_dm_2/2$ and $\boldsymbol t=(t_1,t_2)=(\varepsilon,2\varepsilon)$.
Take $t,s\in\{t_1,t_2\}$ with $\varepsilon$ fixed as $n\to\infty$.

\noindent\textit{Expected-count correction.}
By \eqref{eq:small-covariances},
\begin{equation}
\begin{aligned}
&\frac{(S_n(t_1,t_1),S_n(t_1,t_2),S_n(t_2,t_2))}{A\varepsilon^d}=(1,1,2^d)+O_{d,M}(\varepsilon^{d/2})+o(1),\\
&\frac{(B_n(t_1,t_1),B_n(t_1,t_2),B_n(t_2,t_2))}{\alpha}=(1,1,1)+O_{d,M}(\varepsilon^{d/2})+o(1).
\end{aligned}
\end{equation}
The map $(x,y,z)\mapsto y^2/(xz)$ is smooth at both leading triples, so
\begin{equation}
(\rho_n^*)^2-\rho_n^2
=1-2^{-d}+O_{d,M}(\varepsilon^{d/2})+o(1).
\end{equation}

\noindent\textit{Realised-count correction.}
Use the configurations in Appendix~\ref{sec:per-k-general-proof} with conditional intensity $\lambda=f(X)$ and shared intensity $u\lambda$.
In the first configuration, let $N_t$ count points in the ball $\mathcal B_t$ about the origin and $T_t$ count their unordered pairs at distance at most $t$.
Define $N_s,T_s$ in the second configuration in the same way.
\begin{equation}
\Delta_t(\mathcal P_0\cup\mathcal P_1)=1-N_t+T_t
\quad\text{if }\#\{(\mathcal P_0\cup\mathcal P_1)\cap\mathcal B_{2t}\}\le2.
\end{equation}
Indeed, a path between two neighbours with an intermediate vertex has its first such vertex in $\mathcal B_{2t}$.
Let $N$ count the points of the union of the two configurations in $\mathcal B_{4\varepsilon}$.
The union has intensity $(2-u)\lambda$, so the Poisson mass formula gives
\begin{equation}
\mathbb E(N\mid X)=O_{d,M}(\varepsilon^d),
\qquad
\mathbb E\{(1+N^4)\mathbf 1\{N\ge3\}\mid X\}
=O_{d,M}(\varepsilon^{3d}).
\end{equation}
Both approximations are exact on $\{N\le2\}$.
The packing bound controls the costs, and the approximations are $O(1+N^2)$.
Thus the second bound controls the errors in their conditional means and product moment.
Put $a=\min(t,s)$, $V_t=v_dt^d$ and
\begin{equation}
\begin{aligned}
&L_t(y,z)=\mathbf 1\{y,z\in\mathcal B_t,\ \|y-z\|\le t\},\\
&J_d=\iint_{\mathbb R^d\times\mathbb R^d}L_1(y,z)\,dy\,dz>0.
\end{aligned}
\end{equation}
For positivity, take both points in $\mathcal B_{1/2}$.
In the Poisson factorial moment formula, disjoint terms cancel against the product of the means, and each shared point contributes $u\lambda$.
Hence
\begin{equation}
\begin{aligned}
&\operatorname{cov}(N_t,N_s\mid X)=u\lambda V_a,\\
&\operatorname{cov}(N_t,T_s\mid X)=u\lambda^2\iint \mathbf 1_{\mathcal B_t}(y)L_s(y,z)\,dy\,dz,\\
&\operatorname{cov}(T_t,T_s\mid X)=\tfrac12 u^2\lambda^2 J_da^{2d}+O_{d,M}(\varepsilon^{3d}).
\end{aligned}
\end{equation}
Either member of the mixed pair can be shared, cancelling $1/2$. For two pairs, two shared points give $L_tL_s=L_a$. One shared point leaves three locations in $\mathcal B_{2\varepsilon}$, contributing $O_{d,M}(\varepsilon^{3d})$ by bounded intensities. Interchanging $t$ and $s$ gives the other mixed covariance.
\begin{equation}
\begin{aligned}
&\mathbb E\{\Delta_t(\mathcal P_0\cup\mathcal P_1)\mid X\}=1-\lambda V_t+O_{d,M}(\varepsilon^{2d}),\\
&\operatorname{var}_f(\lambda)=m_3-m_2^2,
\qquad m_3=\mathbb E_f\{f(X)^2\}.
\end{aligned}
\end{equation}
In the covariance of the conditional means, products of a linear term and a remainder are $O_{d,M}(\varepsilon^{3d})$. Total covariance therefore gives, uniformly in $u\in[0,1]$,
\begin{equation}
\label{eq:calibration-local-expansion}
\begin{aligned}
h_{f,d}(u;t,s)=&uM_{f,d}(t,s)+\tfrac12 u^2m_3J_da^{2d}\\
& +(m_3-m_2^2)V_tV_s+O_{d,M}(\varepsilon^{3d}),
\end{aligned}
\end{equation}
where $M_{f,d}(t,s)=m_2V_a+O_{d,M}(\varepsilon^{2d})$ collects the terms linear in $u$ and is independent of $u$.

Dividing $B_{f,d}^\dagger$ by $1-q^2$ preserves its correlation and cancels the linear term in the kernel difference, since
\begin{equation}
\frac{\int_q^1u\,du}{1-q^2}=\int_0^1u\,du=\frac12.
\end{equation}
Integrating the remaining terms in \eqref{eq:calibration-local-expansion} as in \eqref{eq:per-k-general-limits} gives
\begin{equation}
\label{eq:calibration-realised-kernel-gap}
\begin{aligned}
&\frac{B_{f,d}^\dagger(t,s)}{1-q^2}-\Sigma_{f,d}(t,s)=Ua^{2d}-Wt^ds^d+O_{d,M}(\varepsilon^{3d}),\\
&U=\frac{q^2m_3J_d}{6(1+q)},
\qquad W=\frac{qv_d^2(m_3-m_2^2)}{1+q}.
\end{aligned}
\end{equation}
Also, $\Sigma_{f,d}(t,s)=Aa^d+O_{d,M}(\varepsilon^{2d})$.
On dividing the triples by $\varepsilon^d$, the sampling triple is $A(1,1,2^d)+O_{d,M}(\varepsilon^d)$ and the rescaled bootstrap triple differs from it by
\begin{equation}
\varepsilon^d(U-W,\ U-2^dW,\ 2^{2d}(U-W))+O_{d,M}(\varepsilon^{2d}).
\end{equation}
Since $1\le m_2\le M$, both diagonal entries stay uniformly away from zero.
At $A(1,1,2^d)$ the derivative of $y^2/(xz)$ in direction $(x',y',z')$ is $(2y'-x'-2^{-d}z')/(2^d A)$.
Taylor expansion and \eqref{eq:per-k-general-limits} give
\begin{equation}
\begin{aligned}
\rho_n^2-(\rho_n^\dagger)^2
&=\frac{\varepsilon^d}{2^d A}
  \{(1+2^d)(U-W)-2(U-2^dW)\}+O_{d,M}(\varepsilon^{2d})+o(1)\\
&=c_{f,d}\varepsilon^d+O_{d,M}(\varepsilon^{2d})+o(1).
\end{aligned}
\end{equation}
As $m_3\ge m_2^2$ and $W\ge0$, the coefficient is uniformly positive,
\begin{equation}
\label{eq:calibration-gap-constant}
c_{f,d}=(1-2^{-d})\frac{U+W}{A}
\ge (1-2^{-d})\frac{q^2J_d}{3(1+q)v_d}>0.
\end{equation}

\noindent\textit{Inconsistency after variance matching.}
By the uniform bounds, choose $\varepsilon_0(d,M)$ so that both gaps have positive lower limits for fixed $0<\varepsilon<\varepsilon_0(d,M)$.
Write $Y_n=G_n^\circ(\boldsymbol t)^\top$, and first take uniformly bounded deterministic diagonal multipliers $D_n$.
For fixed $R$, products of coordinates clipped to $[-R,R]$ are bounded Lipschitz tests, with error at most
\begin{equation}
\mathbb E\bigl[|Z_i Z_j|\mathbf 1\{\|Z\|_\infty>R\}\bigr]
\le R^{-2}\mathbb E\|Z\|^4=O(R^{-2})
\end{equation}
uniformly in $n$ for $Z=D_nY_n$ and $Z=G_n(\boldsymbol t)$, by the fourth-moment bounds in Appendices~\ref{sec:general-proof} and \ref{sec:per-k-general-proof}.
Under \eqref{eq:bootstrap-consistency}, the bounded test discrepancies converge in probability and hence in mean to zero.
Take $n\to\infty$ and then $R\to\infty$ to obtain
\begin{equation}
\begin{aligned}
\mathbb E_f\{G_n(\boldsymbol t)^\top G_n(\boldsymbol t)\}
&=\mathbb E_f\mathbb E^*\{(D_nY_n)(D_nY_n)^\top\}+o(1)\\
&=D_n\,\mathbb E_f\{\operatorname{cov}^*(Y_n)\}D_n^\top+o(1).
\end{aligned}
\end{equation}
The second equality uses $\mathbb E^*Y_n=0$ for the expected-count correction and $\mathbb E^*Y_n\to0$ in $L^2$ for the realised-count correction.
Since the sampling mean is zero, the sampling and rescaled average conditional covariance matrices agree up to $o(1)$.
At these fixed scales, \eqref{eq:small-covariances} and Theorem~\ref{thm:per-k} give
\begin{equation}
S_n(t_j,t_j)\asymp 1,\qquad
\mathbb E_f\{\operatorname{var}^*(G_n^\circ(t_j))\}\asymp 1,
\qquad j=1,2.
\end{equation}
The oracle multipliers in \eqref{eq:oracle-variance-calibration} are bounded. Covariance agreement keeps the rescaled diagonals away from zero, so invariance of squared correlation contradicts \eqref{eq:correlation-gap}.

Finally, let $D_n$ be data-measurable and converge in probability to a finite deterministic diagonal matrix $D$.
The common $Y_n$ couples the conditional laws, giving
\begin{equation}
\begin{aligned}
d_{\mathrm{BL}}\bigl(
\mathcal L(D_nY_n\mid X_{1:n}),\mathcal L(DY_n\mid X_{1:n})
\bigr)\le\min\{2,\|D_n-D\|\,\mathbb E^*\|Y_n\|\}
\xrightarrow{\mathbb P_f}0.
\end{aligned}
\end{equation}
Here $\mathbb E^*\|Y_n\|=O_P(1)$ by the second-moment bounds.
The triangle inequality reduces consistency for $D_nY_n$ to the deterministic case $DY_n$.

\section[Proof for the m-out-of-n bootstrap]{Proof for the $m$-out-of-$n$ bootstrap}
\label{sec:m-out-of-n-proof}

Fix the grid $\boldsymbol t=(t_1,\ldots,t_k)$ in Theorem~\ref{thm:m-out-of-n}.
Expectations without a superscript average over locations and draws.
Constants $C$ may depend on $d$, $f$ and $\boldsymbol t$.
The packing bound in Appendix~\ref{sec:general-proof} gives $3^d$ per insertion or deletion and $2\cdot3^d$ per replacement.

\noindent\textit{Comparison with a sample of size $\lfloor\kappa\rfloor$.}
The number of equal-label pairs bounds $m-K$, so
\begin{equation}
0\le m-\kappa\le\binom m2/n,
\qquad \kappa\sim m.
\end{equation}
A replacement changes $K$ by at most one, and a change requires the old or new label to occur among the other $m-1$ draws.
This has probability at most $2(m-1)/n$.
Efron--Stein and Cauchy--Schwarz give
\begin{equation}
\label{eq:m-out-count-bound}
\operatorname{var}(K)\le \frac{m(m-1)}n,
\qquad
\mathbb E|K-\kappa|=O(m/\sqrt n).
\end{equation}
Given $K=\ell$, the labels form a uniform $\ell$-subset independently of $X_{1:n}$, so their locations are iid with density $f$ after averaging over $X_{1:n}$.
For such a sample, the count change between radii $r_1,r_2$ is bounded by the number of pairs in the intervening shell.
Conditioning on one endpoint gives the expected bound
\begin{equation}
\label{eq:m-out-radius-bound}
\binom{\ell}{2}\|f\|_\infty v_d|r_1^d-r_2^d|.
\end{equation}
Let $\ell_0=\lfloor\kappa\rfloor$ and define $W_{n,m}$ by
\begin{equation}
W_{n,m}(t_j)
=\frac{H_{n,m}^*(t_j)-\mathbb E H_{n,m}^*(t_j)}{\sqrt\kappa},
\qquad j=1,\ldots,k.
\end{equation}
Couple the unconditional laws using the first $K$ and $\ell_0$ points of one iid sequence independent of $K$.
The packing and shell bounds control the changes in size and radius, and centring at most doubles the $L^1$ error.
\begin{equation}
\begin{aligned}
\mathbb E\|W_{n,m}-G_{\ell_0}(\boldsymbol t)\|
&\le \frac{C}{\sqrt\kappa}
 \{\mathbb E|K-\ell_0|+\ell_0^2|\kappa^{-1}-\ell_0^{-1}|\}+|\sqrt{\ell_0/\kappa}-1|\,\mathbb E_f\|G_{\ell_0}(\boldsymbol t)\|\\
&\le C\{(m/n)^{1/2}+m^{-1/2}\},
\end{aligned}
\end{equation}
where the last step uses \eqref{eq:m-out-count-bound}, \eqref{eq:fourth-fixed} and $0\le\kappa-\ell_0<1$.

\noindent\textit{Conditional law for the expected-count correction.}
For a $1$-Lipschitz $\varphi$, replacing $X_i$ changes $\varphi(W_{n,m})$ by at most $C/\sqrt\kappa$ when the label $i$ is drawn.
Holding labels fixed in the replacement and averaging over them gives a bound $(C/\sqrt\kappa)(\kappa/n)$ for the change in $\mathbb E^*\varphi(W_{n,m})$.
Efron--Stein yields
\begin{equation}
\label{eq:m-out-concentration}
\operatorname{var}_f\{\mathbb E^*\varphi(W_{n,m})\}\le C\kappa/n.
\end{equation}
Applying this to the coordinate functions and using $\mathbb E W_{n,m}=0$ gives $\mathbb E^*W_{n,m}=O_P\{(m/n)^{1/2}\}$.
Since $G_{n,m}^*(\boldsymbol t)=W_{n,m}-\mathbb E^*W_{n,m}$, centring, \eqref{eq:m-out-concentration} and the coupling give, for each fixed bounded Lipschitz $\varphi$,
\begin{equation}
\begin{aligned}
\bigl|\mathbb E^*\varphi\{G_{n,m}^*(\boldsymbol t)\}
-\mathbb E_f\varphi\{G_{\ell_0}(\boldsymbol t)\}\bigr|\le & \operatorname{Lip}(\varphi)\|\mathbb E^*W_{n,m}\|
 +|(\mathbb E^*-\mathbb E)\varphi(W_{n,m})|\\
& +\operatorname{Lip}(\varphi)\mathbb E\|W_{n,m}-G_{\ell_0}(\boldsymbol t)\|\\
=&O_P\{(m/n)^{1/2}+m^{-1/2}\}.
\end{aligned}
\end{equation}

The first-moment bounds for $G_{\ell_0}$ and the coupling yield
\begin{equation}
\mathbb E\|G_{n,m}^*(\boldsymbol t)\|
\le 2\mathbb E\|W_{n,m}\|=O(1),
\qquad \mathbb E_f\|G_{\ell_0}(\boldsymbol t)\|=O(1).
\end{equation}
Take a finite uniform $\eta$-net $\mathcal N$ of the unit bounded Lipschitz class on the radius-$R$ ball, with representatives in that class. Then
\begin{equation}
\begin{aligned}
d_{\mathrm{BL}}\bigl(
\mathcal L\{G_{n,m}^*(\boldsymbol t)\mid X_{1:n}\},
\mathcal L_f\{G_{\ell_0}(\boldsymbol t)\}
\bigr) \le &\max_{\varphi\in\mathcal N}
\bigl|\mathbb E^*\varphi\{G_{n,m}^*(\boldsymbol t)\}
-\mathbb E_f\varphi\{G_{\ell_0}(\boldsymbol t)\}\bigr|
+2\eta\\
&+\frac{2}{R}\{
\mathbb E^*\|G_{n,m}^*(\boldsymbol t)\|
+\mathbb E_f\|G_{\ell_0}(\boldsymbol t)\|\}.
\end{aligned}
\end{equation}
For fixed $R,\eta$, the maximum tends to zero in probability by the fixed-test bound.
Taking $R$ large using Markov's inequality and then $\eta$ small gives
\begin{equation}
d_{\mathrm{BL}}\bigl(
\mathcal L\{G_{n,m}^*(\boldsymbol t)\mid X_{1:n}\},
\mathcal L_f\{G_{\ell_0}(\boldsymbol t)\}
\bigr)\xrightarrow{\mathbb P_f}0.
\end{equation}
Apply the joint central limit theorem in Section~\ref{sec:m-out-of-n} to the Vietoris--Rips filtration in degree zero, with birth and death scales both equal to $t_j$.
Since $\ell_0,n\to\infty$,
\begin{equation}
d_{\mathrm{BL}}\bigl(
\mathcal L_f\{G_{\ell_0}(\boldsymbol t)\},
\mathcal L_f\{G_n(\boldsymbol t)\}
\bigr)\longrightarrow0.
\end{equation}
The triangle inequality gives \eqref{eq:bootstrap-consistency}.

\noindent\textit{Transfer to the realised-count correction.}
Use the same draws for both corrections.
By \eqref{eq:m-out-radius-bound}, given $K=\ell$, changing the radius from $t\kappa^{-1/d}$ to $t\ell^{-1/d}$ gives an expected absolute count difference at most
\begin{equation}
C\ell^2|\ell^{-1}-\kappa^{-1}|
\le C|\ell-\kappa|,
\qquad \ell\le m\sim\kappa.
\end{equation}
For $Y=H_{n,m}^\dagger(t)/K\in[0,1]$,
\begin{equation}
\begin{aligned}
&\frac{KY-\mathbb E^*(KY)}{\sqrt\kappa}=\sqrt\kappa(Y-\mathbb E^*Y)+\frac{(K-\kappa)Y-\mathbb E^*\{(K-\kappa)Y\}}{\sqrt\kappa}.
\end{aligned}
\end{equation}
The last term costs at most $2\mathbb E|K-\kappa|/\sqrt\kappa$ in $L^1$.
Replacing $\sqrt\kappa$ in the first term by $\sqrt K$ costs at most $\mathbb E|K-\kappa|/\sqrt\kappa$, since $|Y-\mathbb E^*Y|\le1$.
Including the radius error after centring gives
\begin{equation}
\mathbb E\|G_{n,m}^\dagger(\boldsymbol t)-G_{n,m}^*(\boldsymbol t)\|
\le\frac{C\mathbb E|K-\kappa|}{\sqrt\kappa}
=O\{(m/n)^{1/2}\}.
\end{equation}
By Markov's inequality, the conditional expectation of this norm is $O_P\{(m/n)^{1/2}\}$.
It bounds the conditional bounded Lipschitz distance and, up to the Lipschitz constant, each fixed-test discrepancy.
Thus the realised-count correction satisfies \eqref{eq:bootstrap-consistency} and the same fixed-test rate at size $\ell_0$.

\bibliographystyle{abbrvnat}
\bibliography{references}

\section*{Acknowledgements}

The author gratefully acknowledges financial support from the EPSRC Centre for Doctoral Training in Mathematics of Random Systems (EP/S023925/1).

\end{document}